\documentclass[hidelinks,onefignum,onetabnum]{siamart250211}
\usepackage[T1]{fontenc}
\usepackage{lmodern}
\usepackage{microtype}
\usepackage{amssymb,booktabs,graphicx,tabularx,algpseudocode}
\usepackage{tikz}
\usetikzlibrary{arrows.meta}
\newsiamremark{remark}{Remark}
\newsiamremark{assumption}{Assumption}
\crefname{assumption}{Assumption}{Assumptions}
\crefname{remark}{Remark}{Remarks}
\newcommand{\R}{\mathbb{R}}
\newcommand{\Z}{\mathbb{Z}}
\newcommand{\hloc}{h_{\mathrm{loc}}}
\newcommand{\Phil}{\Phi}
\newcommand{\Sint}{S}
\newcommand{\Psih}{\Psi_h}

\newcolumntype{Y}{>{\raggedright\arraybackslash}X}

\headers{Weighted Patch Splitting on Hamiltonian Lattices}{Y. Chen, W. Guo, and X. Zhong}
\title{A Weighted Patch-Splitting Method for Learning Symplectic Flow Maps on Hamiltonian Lattices}
\author{Yongsheng Chen\thanks{Beijing International Center for Mathematical Research,
Peking University, Beijing 100871, China (\email{chenys@bicmr.pku.edu.cn}).}
\and Wei Guo\thanks{Department of Mathematics and Statistics, Texas Tech University,
Lubbock, TX 79409, USA (\email{weimath.guo@ttu.edu}).}
\and Xinghui Zhong\thanks{Corresponding author. School of Mathematical Sciences,
Zhejiang University, Hangzhou 310027, China (\email{zhongxh@zju.edu.cn}).}}

\begin{document}
\maketitle

\begin{abstract}
A key objective in learning flow maps for large Hamiltonian lattices from trajectory data
is to preserve symplectic structure while enabling transfer across lattice sizes.
Global symplectic networks typically have fixed input dimensions, and local
kinetic--potential splitting requires a separable Hamiltonian.
We propose a weighted patch-splitting method for separable and non-separable systems.
Spatial weights divide the Hamiltonian into decoupled patch Hamiltonians and
complementary interactions. We learn local symplectic maps from global trajectories
by composing H{\'e}non networks or structured site and bond shears in a Strang-type scheme.
For fixed patch width, local model size and substep count, the parameter count is
independent of the number of sites $N$ and each step costs $O(N)$.
Under suitable regularity, bounded-state and step-size conditions, we establish
size-uniform error bounds in a normalised $\ell^2$ norm for splitting with exact
subflows. On periodic nearest-neighbour lattices, assigning only interpatch bonds
to the complementary Hamiltonian (weight B) gives a one-step bound of
$O(h^3P^{-1/2})$ for step size $h$ and patch width $P$. For this splitting we
derive conditional bounds on the propagation of local approximation errors in one-dimensional separable chains.
At fixed spacing, the models retain comparable finite-time accuracy on
sixteen times as many sites without retraining in one and two dimensions.
On three separable chains, the structured model with weight B yields median relative state errors below
$6\times10^{-4}$ at $t=20$ after transfer from $64$ to $1024$ sites.
\end{abstract}


\section{Introduction}\label{sec:intro}
Large Hamiltonian lattice systems describe phenomena such as nonlinear wave propagation in
anharmonic crystals~\cite{toda1967,benettin2013fput} and optical waveguide
arrays~\cite{kevrekidis2009dnls}. They also arise from spatial semi-discretisations of
Hamiltonian partial differential equations, including the wave, Klein--Gordon, and nonlinear
Schr{\"o}dinger equations~\cite{cohen2008,gauckler2010}. When the Hamiltonian $H$ is known,
symplectic integrators preserve the canonical symplectic structure and exhibit favourable
long-time energy behaviour under suitable
conditions~\cite{sanzserna1994,hairer2000longtime,hairer2006geometric}. When $H$ is unknown and
only discretely sampled trajectories are available, the task is to learn a discrete flow map
with time step $h$ directly from the data. For large lattices, we seek learned flow maps that
preserve symplectic structure and allow the local dynamics learned on a small system to be
used directly on larger ones. Throughout this paper, size transfer means increasing the
number of sites, and thus enlarging the lattice, at fixed lattice spacing.

There are two main structure-preserving routes to learning Hamiltonian dynamics from data.
The first learns the Hamiltonian function and advances the associated vector field by
numerical integration. Examples include Hamiltonian neural
networks~\cite{greydanus2019hnn} and symplectic-training
variants~\cite{chen2020srnn,offen2022,david2023}. The second learns a discrete symplectic
map directly. Examples are SympNets~\cite{jin2020sympnets} and H{\'e}non
networks~\cite{burby2021fast,duruisseaux2023henon}, which compose elementary symplectic
transformations, and methods based on generating functions, Taylor series, and Gaussian
processes~\cite{chentao2021gfnn,tong2021taylor,rath2021}. Learning the flow map directly
builds the time advance into the model and thus provides a route to trajectory-driven
prediction of the dynamics. In the usual global, fixed-dimensional implementations, the
inputs, outputs, and parametrisation of the model depend on the dimension of the full phase
space, so a trained map corresponds to one lattice size. This paper is concerned with how
the spatial structure of a lattice system can be used to make a learned map reusable across
sizes.

One way to handle changes of size is to use representations that are independent of the
discretisation size or to use reduced coordinates. Fourier, factorised Fourier, and convolutional
neural operators~\cite{li2021fno,kovachki2023no,tran2023ffno,raonic2023cno} approximate
continuum mappings with parameters independent of the discretisation size. They typically
address transfer across discretisations of a fixed physical domain and do not in general
enforce symplecticity. Structure-preserving reduced-order models use cotangent-lift POD,
dynamical reduced bases, Hamiltonian operator inference, or nonlinear
manifolds~\cite{peng2016symplectic,afkham2017,pagliantini2021,sharma2022hopinf,buchfink2023}
to approximate the dynamics in low-dimensional coordinates. When interactions repeat across a lattice, we can retain the full state and
apply the same local model at each location. This allows us to enlarge the
domain at fixed spacing by assembling more copies of the local maps.

Existing local structure-preserving models provide a basis for this approach. Hamiltonian
graph networks~\cite{sanchez2019hogn} parametrise the energy function on an interaction
graph, and symplectic graph neural networks (SympGNNs)~\cite{varghese2024sympgnn} construct
shared-parameter symplectic updates using graph-coupled shear layers. For separable Hamiltonians,
splitting the Hamiltonian into kinetic and potential energies gives a natural
local time-stepping scheme. For systems with coordinate--momentum coupling,
the local maps must represent the coupled dynamics, and their assembly must
account for interactions across patch boundaries. Related
spatial decompositions and local commutator estimates have appeared in additive parabolic
splittings~\cite{mathew1998dd,arraras2015,vabishchevich2017}, locally symplectic
volume-preserving maps~\cite{bajars2023}, and quantum lattice
simulation~\cite{abanin2017floquet,childs2021trotter,haah2023quantum}. These studies motivate
the use of spatial decompositions in constructing local updates and analysing their errors.
We therefore study how a spatial decomposition of the Hamiltonian can be combined with the learning of
shared local flow maps and how the error of the assembled map depends on lattice size
and the choice of weights.

We propose a weighted patch-splitting method for periodic Hamiltonian lattices.
We assign periodic weights to the site and bond terms and set the bond
weights to zero at patch boundaries. This gives a decomposition $H=H_1+H_2$,
where $H_1$ is a sum of mutually decoupled patch Hamiltonians and $H_2$
contains the complementary interactions. The weights determine which
interactions enter each subproblem and how they are distributed in space.
In particular, weight B assigns all site terms and all bonds within a patch
to $H_1$, leaving only the bonds between neighbouring patches in $H_2$.
We approximate the two subflows by shared symplectic maps and assemble
them by Strang splitting~\cite{strang1968,mclachlan2002splitting,blanes2024splitting},
applying the interface map before and after the patch update.

We consider two parametrisations of the local maps. The first uses a
H{\'e}non network for the patch flow and a potential shear or a H{\'e}non
network for the interface flow, according to the form of $H_2$. This
construction accommodates coordinate--momentum coupling and uses the same
assembly for separable and non-separable systems. The second exploits the
site and bond structure of one-dimensional chains. We use symplectic shears
generated by Hamiltonians with explicit flows~\cite{feng1998variations,tapley2024symplectic},
apply the spatial weights to their generators and compose the shears
symmetrically within each subproblem. The parameters are shared across
sites, across bonds of the same type and across time substeps. We train both
parametrisations on global trajectories without local Hamiltonian or subflow
data. Once trained, the same local maps advance the full state on lattices
of different sizes.

The main contributions of this paper are as follows.
\begin{enumerate}
\item We develop a weighted spatial splitting for learning symplectic flow
maps on separable and non-separable Hamiltonian lattices. The construction
supports both H{\'e}non networks and structured compositions of symplectic
shears. For fixed patch width, local model size and substep count, the
number of parameters is independent of the number of sites $N$, and the cost
per step is $O(N)$.

\item For general local Hamiltonians, we establish size-uniform bounds in a
normalised $\ell^2$ norm for splitting with exact subflows. Under suitable
regularity, bounded-state and step-size conditions, the one-step error is
$O(h^3)$ (Theorem~\ref{thm:T1}). With additional flow-containment conditions,
the finite-time error is $O(h^2)$~\eqref{eq:T1_global}. The bounds quantify
the effect of weight differences and their spatial distribution, yielding
an interface-density factor $P^{-1/2}$ for weight B on periodic nearest-neighbour
lattices of patch width $P$. For one-dimensional separable chains with weight B,
we derive conditional bounds for the propagation of local approximation
errors (Theorem~\ref{thm:T2}) and extend them to several substeps per
observation interval.

\item We use a Bloch reduction and nonlinear mesh-refinement tests to
study how the weights affect stability and accuracy on Klein--Gordon lattices.
On the Fermi--Pasta--Ulam--Tsingou (FPUT), Toda and Klein--Gordon chains
at $N=64$ and $1024$, the median state
errors of the most accurate baseline at $t=20$ are $3.3$ to $7.9$ times
those of the structured model with weight B (Table~\ref{tab:main}).
Experiments in one and two dimensions, including non-separable discrete
nonlinear Schr{\"o}dinger (DNLS) systems, show that the learned maps retain
comparable finite-time accuracy when transferred without retraining to
lattices with sixteen times as many sites at fixed spacing. We also compare
the weights at fixed substep counts and under a common time budget and
examine how local approximation affects long-time behaviour.
\end{enumerate}

Section~\ref{sec:splitting} introduces the weighted splitting and the local
assembly. Section~\ref{sec:analysis} analyses the splitting error and the
propagation of local approximation errors. Section~\ref{sec:learned}
describes the two parametrisations and their training. Section~\ref{sec:experiments}
reports the numerical results, and Section~\ref{sec:discussion} concludes
with directions for further work.
\section{Hamiltonian splitting by patch decomposition}\label{sec:splitting}

\subsection{Hamiltonian lattices and the learning objective}\label{sec:setting}
Consider a periodic chain $\Z_N=\{0,\dots,N-1\}$ of $N$ sites. Writing $q_i$ and $p_i$ for the
canonical coordinate and conjugate momentum at site $i$, the system state is
$x=(q,p)\in\R^{2N}$ with $q=(q_i)_{i\in\Z_N}$ and $p=(p_i)_{i\in\Z_N}$. A translation-invariant
nearest-neighbour Hamiltonian takes the form
\begin{equation}\label{eq:H_gen}
\begin{aligned}
 H(q,p)&=\sum_{i\in\Z_N}h^{\rm s}_i+\sum_{i\in\Z_N}h^{\rm b}_i,\\
 h^{\rm s}_i&=h^{\rm s}(q_i,p_i),\qquad
 h^{\rm b}_i=h^{\rm b}(q_i,p_i,q_{i+1},p_{i+1}).
\end{aligned}
\end{equation}
The smooth functions $h^{\rm s}:\R^2\to\R$ and $h^{\rm b}:\R^4\to\R$ represent the site energy
and the interaction energy of adjacent sites; the same functions apply across the lattice, with
all site indices taken modulo $N$. The dynamics satisfy
\[
 \dot q_i=\frac{\partial H}{\partial p_i},\qquad
 \dot p_i=-\frac{\partial H}{\partial q_i}.
\]
For any smooth Hamiltonian $G$, we write $\varphi^G_t$ for its time-$t$ flow map.

For a separable chain with unit mass and interactions depending on adjacent coordinate
differences, the site energy is $h^{\rm s}(q_i,p_i)=\tfrac12p_i^2+U(q_i)$ and the bond energy is
$h^{\rm b}_i=W(q_{i+1}-q_i)$, giving
\begin{equation}\label{eq:H}
 H(q,p)=\frac12\sum_{i\in\Z_N}p_i^2+\sum_{i\in\Z_N}U(q_i)+\sum_{i\in\Z_N}W(q_{i+1}-q_i),
\end{equation}
where $U:\R\to\R$ is a smooth on-site potential and $W:\R\to\R$ is a smooth interaction
potential.

In the learning problem, the energy functions are unknown. Given full-state trajectories sampled
at time step $h>0$ on a periodic chain of fixed size, the objective is to learn
\[
 \widehat\Psi_h^{(N)}:\R^{2N}\to\R^{2N},\qquad
 \widehat\Psi_h^{(N)}(x)\approx\varphi^H_h(x),
\]
abbreviated as $\widehat\Psi_h$ when the system size is clear from context. Exploiting
translation invariance and local interactions, the model constructs a symplectic full-state
update from shared local maps and reuses the trained parameters across compatible lattice sizes.

Size transfer refers to enlarging the periodic domain by increasing $N$ while keeping the lattice
spacing and local interaction law fixed. State errors across lattice sizes are measured in the
per-site root-mean-square norm
\[
 \|v\|_N=N^{-1/2}\|v\|_2,\qquad v\in\R^{2N},
\]
where $\|\cdot\|_2$ denotes the Euclidean norm.

\subsection{Patch decomposition and shared local subproblems}\label{sec:weights}
Let the integer $P\ge1$ divide $N$, and partition the periodic chain into $K=N/P$ disjoint local
blocks, called patches:
\[
 \mathcal Q_j=\{jP,\dots,(j+1)P-1\},\qquad j=0,\dots,K-1.
\]
In each patch state $x_{\mathcal Q_j}=(q_{\mathcal Q_j},p_{\mathcal Q_j})\in\R^{2P}$, the
coordinates and momenta are ordered separately using the same local site ordering.

Given site weights $a_i\in[0,1]$ and bond weights $b_i\in[0,1]$, define
\begin{equation}\label{eq:H12}
 H_1=\sum_{i\in\Z_N}a_i\,h^{\rm s}_i+\sum_{i\in\Z_N}b_i\,h^{\rm b}_i,\qquad H_2=H-H_1.
\end{equation}
We call $(a,b)$ \emph{admissible} if $b_{(j+1)P-1}=0$ for all $j=0,\dots,K-1$, assigning every
bond crossing a patch boundary to $H_2$. We take $P$-periodic weights satisfying $a_{i+P}=a_i$
and $b_{i+P}=b_i$.

Every nonzero term of $H_1$ depends on variables within a single patch, so the patches evolve
independently under $H_1$. Translation invariance and $P$-periodicity give every patch the same
local Hamiltonian $\hloc:\R^{2P}\to\R$, whence
\begin{equation}\label{eq:decouple}
 H_1(x)=\sum_{j=0}^{K-1}\hloc(x_{\mathcal Q_j}),\qquad
 \varphi^{H_1}_t=\bigotimes_{j=0}^{K-1}\varphi^{\hloc}_t.
\end{equation}
Here $\bigotimes$ denotes the Cartesian product of maps acting on disjoint sets of canonical
variables. The identity holds wherever the local flows exist. For fixed $P$ and weight pattern, increasing $N$ changes
only the number of identical local factors, while $H_2$ collects the inter-patch bonds together
with any site and interior-bond shares not assigned to $H_1$.

\subsection{Weight choices and their roles}\label{sec:abc}
We compare three weight choices to examine how the allocation of site and bond terms
affects splitting error and stability. To define the tapered weights, introduce
the $P$-periodic tent function
\[
 w(s)=
 \begin{cases}
  2s/P, & 0\le s\le P/2,\\
  2(P-s)/P, & P/2\le s\le P,
 \end{cases}
 \qquad w(s+P)=w(s),
\]
with sampling coordinates $s=i+\tfrac12$ for site $i$ and $s=i+1$ for bond $(i,i+1)$. The
function $w$ vanishes at the inter-patch bond positions $s=jP$ and attains $1$ at the patch
midpoints $s=(j+\tfrac12)P$. We consider three $P$-periodic admissible weights.
\begin{description}
 \item[\normalfont\bfseries Weight A (tent weights on site and bond terms):] Taking $P$ even, set
   \[
    a_i=w\bigl(i+\tfrac12\bigr),\qquad b_i=w(i+1).
   \]
   Since $1-w(s)=w(s+P/2)$, the complementary weights $(1-a,1-b)$ equal $(a,b)$ shifted by half a period, giving
   \[
    H_1(x)=\sum_{j=0}^{K-1}\hloc(x_{\mathcal Q_j}),\qquad
    H_2(x)=\sum_{j=0}^{K-1}\hloc(x_{\mathcal Q'_j}),
   \]
   on the shifted patches $\mathcal Q'_j=\{jP+P/2,\dots,(j+1)P+P/2-1\}$ (modulo $N$). Both patch
   families share the same local Hamiltonian $\hloc$, with the coordinates and momenta in
   $x_{\mathcal Q'_j}$ each ordered by $r=0,\dots,P-1$ at site $(jP+P/2+r)\bmod N$.
 \item[\normalfont\bfseries Weight B (unsplit site terms and interior bonds):] Set
   \[
    a_i=1,\qquad
    b_i=
    \begin{cases}
     0, & i\equiv P-1\pmod P,\\
     1, & \text{otherwise}.
    \end{cases}
   \]
   Here $H_1$ retains all site terms and interior bonds, while $H_2$ contains only the
   inter-patch bonds (Figure~\ref{fig:method}(a)):
   \[
    H_2=\sum_{j=0}^{K-1}h^{\rm b}_{(j+1)P-1}.
   \]
 \item[\normalfont\bfseries Weight C (unsplit site terms, tent-weighted bonds):] Set
   \[
    a_i=1,\qquad b_i=w(i+1),
   \]
   so that $H_1$ retains all site terms and tapered interior bonds, while
   \[
    H_2=\sum_{i\in\Z_N}\bigl[1-w(i+1)\bigr]h^{\rm b}_i.
   \]
\end{description}

For the separable chain~\eqref{eq:H}, weights B and C make $H_2$ depend on $q$ alone, and its
exact flow is a momentum shear, also called a \emph{kick}:
\begin{equation}\label{eq:kick}
 \varphi^{H_2}_t(q,p)=\bigl(q,\;p-t\,\nabla_q H_2(q)\bigr).
\end{equation}
Under weight A, both sub-Hamiltonians contain kinetic terms. We use B for the H{\'e}non networks
because it confines $H_2$ to the bonds crossing patch boundaries. Thus the learned patch
map accounts for all interactions within a patch, and the interface map acts only near
the boundaries. For the separable chain, this map can be parametrised as a momentum shear.
The structured maps of Section~\ref{sec:structured} allow us to compare all three weights.

\subsection{Hamiltonian splitting and composition of learned symplectic maps}\label{sec:strang}
For $H=H_1+H_2$, one step of Strang splitting~\cite{strang1968,hairer2006geometric} is
\begin{equation}\label{eq:strang}
 \Psih=\varphi^{H_2}_{h/2}\circ\varphi^{H_1}_h\circ\varphi^{H_2}_{h/2},
\end{equation}
evolving sequentially for $h/2$ under $H_2$, for $h$ under $H_1$, and for $h/2$ under $H_2$. By~\eqref{eq:decouple},
the middle stage applies $\varphi^{\hloc}_h$ independently on every patch; for the separable
chain~\eqref{eq:H}, the outer stages are momentum shears~\eqref{eq:kick} under weights B and C,
and apply $\varphi^{\hloc}_{h/2}$ on the shifted patches $\mathcal Q'_j$ under weight A.

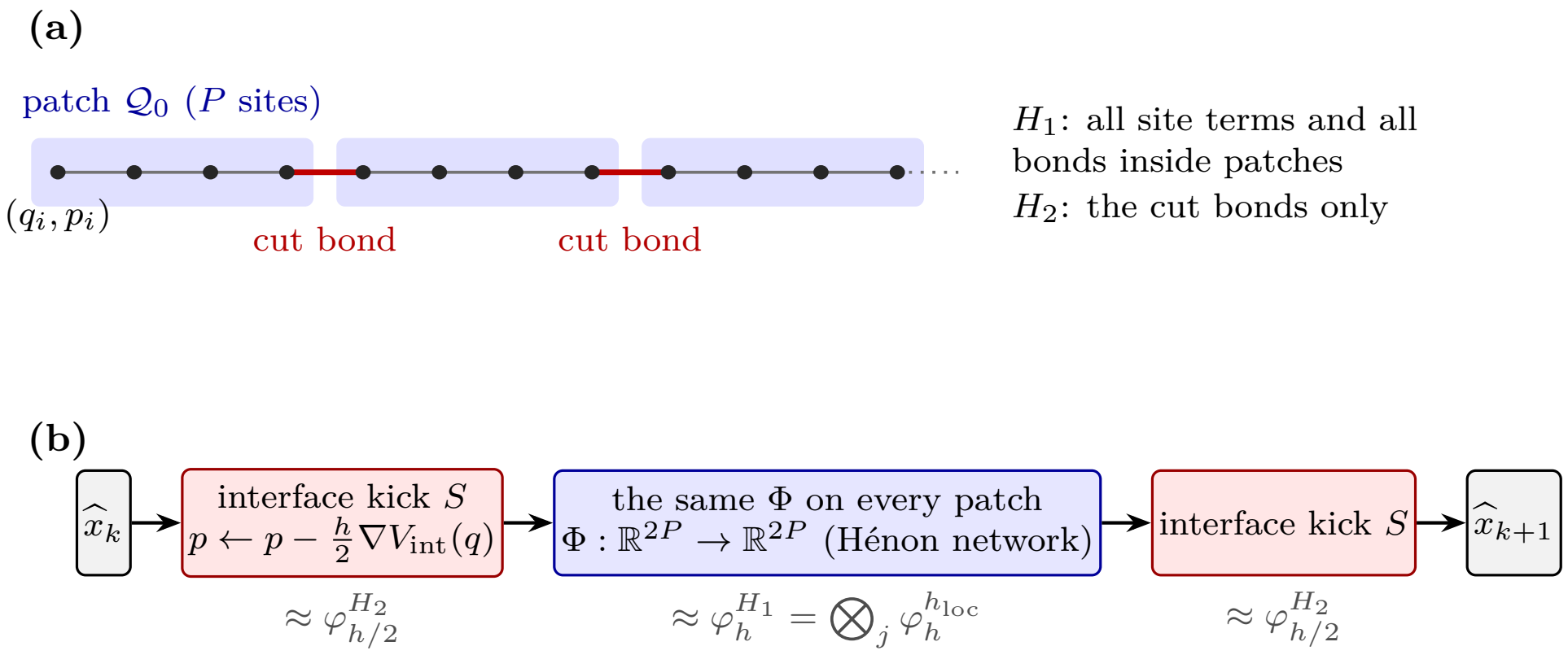
\begin{figure}[!htbp]
\centering
\begin{tikzpicture}[x=0.62cm,y=0.58cm,font=\footnotesize]
 \node[anchor=west,font=\small\bfseries] at (-0.6,2.0) {(a)};
 \foreach \j in {0,1,2}{\fill[blue!12,rounded corners=2pt] (4*\j-0.35,-0.48) rectangle (4*\j+3.35,0.48);}
 \foreach \i in {0,...,10}{\pgfmathtruncatemacro{\r}{mod(\i,4)}%
   \ifnum\r=3 \draw[red!75!black,line width=1.3pt] (\i,0)--(\i+1,0);%
   \else \draw[black!55,line width=0.7pt] (\i,0)--(\i+1,0);\fi}
 \draw[black!55,line width=0.7pt,dotted] (11,0)--(11.8,0);
 \foreach \i in {0,...,11}{\fill[black!85] (\i,0) circle (0.1);}
 \node[blue!60!black,anchor=south] at (1.5,0.52) {patch $\mathcal Q_0$ ($P$ sites)};
 \node[red!70!black,anchor=north] at (3.5,-0.55) {cut bond};
 \node[red!70!black,anchor=north] at (7.5,-0.55) {cut bond};
 \node[anchor=north] at (0,-0.15) {$(q_i,p_i)$};
 \node[anchor=west,align=left] at (12.3,0.1)
   {$H_1$: all site terms and all\\ bonds inside patches\\[1pt]
    $H_2$: the cut bonds only};
 \begin{scope}[yshift=-2.85cm]
 \node[anchor=west,font=\small\bfseries] at (-0.6,1.15) {(b)};
 \tikzset{st/.style={draw,rounded corners=2pt,minimum height=0.85cm,inner xsep=1.5pt,align=center,line width=0.6pt}}
 \tikzset{next stage/.style={st,anchor=west,xshift=4mm}}
 \node[st,fill=black!5] (x0) at (0.6,0) {$\widehat x_k$};
 \node[next stage,fill=red!10,draw=red!60!black] (s1) at (x0.east) {interface kick $\Sint$\\ $p\leftarrow p-\tfrac h2\nabla V_{\rm int}(q)$};
 \node[next stage,fill=blue!10,draw=blue!60!black] (ph) at (s1.east) {the same $\Phil$ on every patch\\ $\Phil:\R^{2P}\to\R^{2P}$ (H{\'e}non network)};
 \node[next stage,fill=red!10,draw=red!60!black] (s2) at (ph.east) {interface kick $\Sint$};
 \node[next stage,fill=black!5] (x1) at (s2.east) {$\widehat x_{k+1}$};
 \foreach \src/\dst in {x0/s1,s1/ph,ph/s2,s2/x1}
   \draw[-{Stealth[length=2mm]},thick] (\src.east)--(\dst.west);
 \node[anchor=north,black!70] at (s1.south) {$\approx\varphi^{H_2}_{h/2}$};
 \node[anchor=north,black!70] at (ph.south) {$\approx\varphi^{H_1}_{h}=\bigotimes_j\varphi^{\hloc}_h$};
 \node[anchor=north,black!70] at (s2.south) {$\approx\varphi^{H_2}_{h/2}$};
 \end{scope}
\end{tikzpicture}
\caption{Weight-B decomposition and learned assembly on a periodic chain with $N=KP$,
$P\ge4$. (a) Site terms and interior bonds form the decoupled patch Hamiltonians in $H_1$;
inter-patch bonds form $H_2$. (b) The learned step~\eqref{eq:assembly} places the shared patch
map $\Phil$ between two half-step interface updates $\Sint$. Here $\widehat x_k$ denotes the
predicted state after $k$ steps. The panel shows the separable
case, where the interface is a momentum shear; general interfaces are described in
Sections~\ref{sec:2d} and~\ref{sec:what}. Parameters are shared across patches and interfaces.
The network maps are symplectic almost everywhere as described in Section~\ref{sec:param}.}\label{fig:method}
\end{figure}

For weight B at fixed step size $h$, representing the full-step patch update by a shared local symplectic map
$\Phil:\R^{2P}\to\R^{2P}$ and the half-step interface update by a symplectic map
$\Sint:\R^{2N}\to\R^{2N}$ gives the learned step (Figure~\ref{fig:method}(b))
\begin{equation}\label{eq:assembly}
 \widehat\Psi_h=\Sint\circ\Bigl(\bigotimes_{j=0}^{K-1}\Phil\Bigr)\circ\Sint.
\end{equation}
On the separable chain~\eqref{eq:H},
\[
 \Sint(q,p)=\Bigl(q,\;p-\tfrac h2\nabla_q V_{\rm int}(q)\Bigr),
\]
where $V_{\rm int}:\R^N\to\R$ sums a shared local scalar potential over the interface windows,
each window consisting of adjacent sites straddling a patch boundary.

Because distinct patches act on disjoint canonical coordinate pairs, the Cartesian product of
$C^1$ symplectic patch maps preserves the canonical symplectic structure on each patch subspace
and hence on $\R^{2N}$. If $V_{\rm int}\in C^2(\R^N)$, the interface shear is the exact
time-$h/2$ Hamiltonian flow of $V_{\rm int}(q)$ and remains symplectic even when the local
windows overlap. Consequently, whenever $\Phil$ and $\Sint$ are $C^1$ symplectic maps,
$\widehat\Psi_h$ is symplectic on $\R^{2N}$ for every lattice size with $P\mid N$.

Fixing the patch and interface-window sizes and sharing the parameters of $\Phil$ and $\Sint$
across all locations makes the trainable parameter count independent of $N$. Under the required
smoothness and subflow-existence conditions, Strang splitting with exact
subflows~\eqref{eq:strang} is time-symmetric and second-order accurate; symplecticity of the
learned composition~\eqref{eq:assembly} follows from its component maps, whereas time symmetry
and second-order convergence would require additional conditions.

\subsection{Two-dimensional lattices and non-separable systems}\label{sec:2d}
Consider a two-dimensional periodic grid $\Z_n^2$ of $N=n^2$ sites, where each site
$i=(i_1,i_2)\in\Z_n^2$ carries canonical variables $(q_i,p_i)$ and $x=(q,p)\in\R^{2N}$. Suppose
the Hamiltonian consists of translation-invariant site terms and nearest-neighbour bond
interactions along the two coordinate axes. Taking an integer $P\ge1$ dividing $n$, partition
$\Z_n^2$ into $K=(n/P)^2$ disjoint $P\times P$ patches $\mathcal Q_j$. Under weight B, site terms
and interior bonds belong to $H_1$ and inter-patch bonds belong to $H_2$. Ordering the
coordinates and momenta in each patch state
$x_{\mathcal Q_j}=(q_{\mathcal Q_j},p_{\mathcal Q_j})\in\R^{2P^2}$ separately by a common local
site ordering, the flow of $H_1$ again factorises into a Cartesian product of identical local
flows as in~\eqref{eq:decouple}.

Collecting the bonds crossing vertical and horizontal patch boundaries into $H_2^{\rm vert}$ and
$H_2^{\rm horiz}$ gives
\[
 H_2=H_2^{\rm vert}+H_2^{\rm horiz}.
\]
When both parts depend on $q$ alone, their exact flows are commuting momentum shears,
\[
 \varphi^{H_2}_t=\varphi^{H_2^{\rm horiz}}_t\circ\varphi^{H_2^{\rm vert}}_t.
\]
The corresponding learned interface update is generated by the total potential
$V_{\rm int}=V_{\rm int}^{\rm vert}+V_{\rm int}^{\rm horiz}$, summing shared local window
potentials along the vertical and horizontal patch boundaries; even when windows overlap near
patch corners, $V_{\rm int}$ defines a single half-step momentum shear
$p\mapsto p-\tfrac h2\nabla_q V_{\rm int}(q)$.

Site and bond energies in one or two dimensions may also depend on both $q$ and $p$. Under
weight B, $(q,p)$-coupling within site terms and interior bonds is represented by a general
symplectic patch map $\Phil$. When the total interface Hamiltonian $H_2$ depends on $p$, its flow
is generally not a pure momentum shear, and the learned interface update uses shared
local symplectic maps. In one dimension these maps act on interface windows; in two dimensions we
construct directional updates and compose them sequentially,
\[
 \Sint=\Sint_{\rm horiz}\circ\Sint_{\rm vert}.
\]
Maps acting on mutually disjoint windows apply in parallel, whereas maps on overlapping windows
are composed in a prescribed order. The directional updates need not commute, yet their
composition preserves symplectic structure when each factor is symplectic. For noncommuting
directional Hamiltonians, replacing both outer stages in~\eqref{eq:strang} by the same ordered
pair of exact directional flows generally introduces an $O(h^2)$ local error that must be
included in the splitting estimate.

The two-dimensional one-step update takes the same composite form~\eqref{eq:assembly} with
$\Phil:\R^{2P^2}\to\R^{2P^2}$ and is symplectic whenever $P\mid n$ and the component maps are
$C^1$ symplectic. Interfaces of the same orientation share local parameters; if the dynamics are
invariant under exchanging the two coordinate axes, both orientations can share a single
parameter set after transposing local coordinates.

\section{Size-uniform error analysis}\label{sec:analysis}
Writing $\varphi^H_h$ for the exact flow, $\Psih$ for the Strang map~\eqref{eq:strang} with exact
subflows, and $\widehat\Psi_h$ for the learned map~\eqref{eq:assembly}, we separate the errors as
\[
 \|\widehat\Psi_h(x)-\varphi^H_h(x)\|_N
 \le \|\widehat\Psi_h(x)-\Psih(x)\|_N+\|\Psih(x)-\varphi^H_h(x)\|_N.
\]
We first bound the splitting error for local Hamiltonians, then the propagation of local
approximation errors for the one-dimensional separable chain~\eqref{eq:H}.

\subsection{Splitting error for local Hamiltonians}\label{sec:T1}
Consider a system of $N$ sites, each carrying a fixed number $d$ of canonical pairs, and write
the state as $x=(z_i)$, where $z_i\in\R^{2d}$ collects the canonical variables at site $i$ and
$|z_i|$ denotes its Euclidean norm. Let
\[
 \|v\|_N=N^{-1/2}\|v\|_2,\qquad
 \mathcal K_r=\bigl\{x:|z_{i,\ell}|\le r\text{ for all }i,\ 1\le\ell\le2d\bigr\}.
\]
Consider a local Hamiltonian and its weighted splitting
\begin{equation}\label{eq:Hlocal}
 H=\sum_\alpha h_\alpha(x_{S_\alpha}),\qquad
 H_1=\sum_\alpha w_\alpha h_\alpha,\qquad H_2=H-H_1,
 \qquad 0\le w_\alpha\le1.
\end{equation}
Here $S_\alpha$ is the set of sites on which $h_\alpha$ depends. Each term involves at most
$s$ sites, and each site is involved in at most $m$ terms. Fix
$\rho>0$ and assume that every local term is of class $C^3$ on an open neighbourhood of
$\mathcal K_{3\rho}$. The derivatives of orders one to three on $\mathcal K_{3\rho}$ are
uniformly bounded across all local terms, independently of $N$ and the patch width, with
$d$, $s$, and $m$ fixed. Derivatives of a local term are measured
in the operator norms induced by the Euclidean norm on its local coordinates.

For the nearest-neighbour Hamiltonian~\eqref{eq:H_gen}, the local terms are the site and bond
energies, with weights $a_i$ and $b_i$, respectively.

For the site ordering $x=(z_i)$, let $J=\bigoplus_i J_{2d}$ be the canonical symplectic matrix,
write $X_\alpha=J\nabla h_\alpha$, and use the Lie bracket
$[A,B]=DB\,A-DA\,B$. For every bracket
$[X_\alpha,X_\beta]$ that does not vanish identically on $\mathcal K_{3\rho}$, we record the
weight difference at each site in the union of the two supports:
\begin{equation}\label{eq:delta2}
 \Delta_i=\max_{\substack{i\in S_\alpha\cup S_\beta\\
 [X_\alpha,X_\beta]\not\equiv0\ \mathrm{on}\ \mathcal K_{3\rho}}}
 |w_\alpha-w_\beta|,
 \qquad
 \delta_2=\Bigl(\frac1N\sum_i\Delta_i^2\Bigr)^{1/2}.
\end{equation}
The maximum over the empty set is taken to be zero. The quantity $\delta_2$ reflects both the
size of the weight differences and their spatial distribution.

\begin{theorem}[Size-uniform splitting error]\label{thm:T1}
Under the assumptions stated above, there exist constants $C,h_0>0$, depending only on $\rho$, $d$, $s$, $m$, and the bounds on the
local derivatives above, such that for all $x\in\mathcal K_\rho$ and $0<h\le h_0$ the Strang map
\[
 \Psih=\varphi^{H_2}_{h/2}\circ\varphi^{H_1}_h\circ\varphi^{H_2}_{h/2}
\]
and the exact flow $\varphi^H_h$ both exist at $x$, and
\begin{equation}\label{eq:T1}
 \|\Psih(x)-\varphi^H_h(x)\|_N\le C\,\delta_2\,h^3.
\end{equation}
\end{theorem}
\begin{proof}
Let $F_j=X_{H_j}$ denote the Hamiltonian vector field of $H_j$ ($j=1,2$), and set $F=F_1+F_2$ and
$Y=[F_1,F_2]$. By bilinearity and antisymmetry of the bracket,
\[
 Y=\sum_{\alpha<\beta}(w_\alpha-w_\beta)[X_\alpha,X_\beta].
\]
Since the local supports and the number of terms meeting each site are bounded, for every
$G\in\{F,F_1,F_2\}$ the site-wise velocity is uniformly bounded on $\mathcal K_{3\rho}$, and the
block row sums and block column sums of $DG$ are uniformly bounded there. The block Schur
estimate then gives $\|DG\|_{2\to2}\le L$, with $L$ independent of $N$ and of the weights.

The same local counting gives
\[
 |Y_i|+\sum_k\|\partial_{z_k}Y_i\|\le C\,\Delta_i .
\]
Hence, in $[F_j,Y]=DY\,F_j-DF_j\,Y$, bounding the first term row by row with $\Delta_i$ and the
site-wise velocity bound on $F_j$, and the second term with the $\ell^2$ operator bound on
$DF_j$, we obtain
\[
 \|[F_j,Y]\|_2\le C\,\|\Delta\|_2,\qquad j=1,2.
\]
Only the derivatives of the local Hamiltonians up to order three enter here.

Write $\phi_j(t)=\varphi^{H_j}_t$ and $\psi(t)=\Psi_t(x)$, and define the push-forward
$T_j(t)Z=(D\phi_j(t)\,Z)\circ\phi_j(-t)$. Taking $h_0$ sufficiently small, the uniform velocity
bound and the continuation of local solutions show that the three stages of the splitting path
and the comparison paths of $\varphi^H_{h-t}(\psi(t))$ all remain in $\mathcal K_{3\rho}$ for
$0\le t\le h\le h_0$. Along each such path, the first variational equation bounds the
$\ell^2$ operator norm of the flow derivative by $e^{L\tau}$, where $\tau$ is the elapsed
time along that path.

From $T_j(t)Z-Z=-\int_0^tT_j(r)[F_j,Z]\,dr$, the defect $\xi(t)=\psi'(t)-F(\psi(t))$ satisfies the
exact identity
\[
 \begin{aligned}
 \xi(t)={}&\int_0^{t/2}r\,\bigl(T_2(r)[F_2,Y]\bigr)(\psi(t))\,dr\\
 &+\frac12\int_0^t(t-r)\,\bigl(T_2(t/2)T_1(r)[F_1,Y]\bigr)(\psi(t))\,dr.
 \end{aligned}
\]
The base points of the two push-forwards lie on the third and the second stage of the splitting
path, respectively, so the bounds above apply. Therefore $\|\xi(t)\|_2\le C\,t^2\|\Delta\|_2$.
Finally, the Alekseev--Gr{\"o}bner formula~\cite[Thm.~I.14.5]{hairer1993ode} gives
\[
 \Psih(x)-\varphi^H_h(x)
 =\int_0^hD\varphi^H_{h-t}\bigl(\psi(t)\bigr)\,\xi(t)\,dt.
\]
Applying the variational bound and dividing by $\sqrt N$ yields~\eqref{eq:T1}.
\end{proof}

Let $0<h\le h_0$ and $nh\le T$. Suppose that $x_k=\Psih^k(x)\in\mathcal K_\rho$ for all
$0\le k<n$, and that for each such $k$ the exact flow started from any point on the line segment
joining $\Psih(x_k)$ and $\varphi^H_h(x_k)$ exists and remains in $\mathcal K_{3\rho}$ on
$[0,(n-k-1)h]$. Then telescoping and the variational bound above give
\begin{equation}\label{eq:T1_global}
 \|\Psih^n(x)-\varphi^H_{nh}(x)\|_N
 \le C\,\delta_2\,T\,e^{LT}h^2.
\end{equation}

\paragraph{Weight B.}
Consider a periodic chain consisting of single-site terms and bond terms between adjacent sites,
with $N\ge2$ and $P\mid N$. All site terms and all bonds interior to a patch have weight $1$, and
the cut bonds have weight $0$. Each cut bond can contribute to $\Delta_i$ at no more than four sites,
namely its two endpoints and their neighbours along the chain. Since there are $N/P$ cut bonds
and $\Delta_i\le1$, under the hypotheses of Theorem~\ref{thm:T1} and after adjusting the
constant $C$ we obtain
\begin{equation}\label{eq:T1-B}
 \delta_2\le\sqrt{\min(1,4/P)},\qquad
 \|\Psih(x)-\varphi^H_h(x)\|_N\le C\,h^3P^{-1/2}.
\end{equation}
For a separable chain with single-site kinetic terms and coordinate-dependent site and bond
potentials, only the two endpoints of each cut bond contribute, and $4/P$ can be replaced by
$2/P$. On a periodic
lattice of fixed dimension $D$, if the bonds are aligned with the coordinate axes, $P$ divides
the length in each direction, and each direction contains at least two sites, then the same
weights with cubic patches of side $P$ give the corresponding bound
$\delta_2\le\sqrt{\min(1,4D/P)}$. The constant may depend on $D$, but not on the system size or
on $P$.

\paragraph{Weights A and C.}
For the separable chain~\eqref{eq:H}, terms depending only on $q$ commute, and the kinetic and
on-site potential terms at site $i$ have the same weight $a_i$. Thus only differences of the form
$a_j-b_j$ and $a_j-b_{j-1}$ enter $\Delta$. Under weight A, both have magnitude $1/P$, so
$\delta_2\le1/P$ and~\eqref{eq:T1} gives $Ch^3/P$. Under weight C, these differences are
$1-b_j$ and $1-b_{j-1}$; the estimate $\delta_2\le1$ gives no decay with $P$.

The bounds concern exact subflows. Directional approximations of the interface flow add
a splitting error; replacing subflows by learned maps introduces the local approximation
errors considered next.

\subsection{Local approximation error and size transfer}\label{sec:T2}
For the one-dimensional separable chain~\eqref{eq:H}, consider weight B with $N=KP$
($K\in\Z_{\ge1}$) and $P\ge4$. Let $\Phil:\R^{2P}\to\R^{2P}$ denote
the shared patch map, and let $\Sint_{\mathrm{win}}:\R^8\to\R^8$ denote the shared interface map
acting on the canonical variables of the ordered four-site window $(jP-2,jP-1,jP,jP+1)$ (modulo $N$)
straddling each cut bond. Because $P\ge4$, these $K$ interface windows are mutually disjoint;
write $\Sint^\otimes:\R^{2N}\to\R^{2N}$ for the
resulting global interface update, denoted by $\Sint$ in~\eqref{eq:assembly}, acting as
$\Sint_{\mathrm{win}}$ on each window and as the
identity on the remaining $P-4$ sites of each patch. The learned one-step map takes the form
\[
 \widehat\Psi_h=\Sint^\otimes\circ\Phil^\otimes\circ\Sint^\otimes,\qquad
 \Phil^\otimes=\bigotimes_{j=0}^{K-1}\Phil.
\]

Suppose that the exact patch flow $\varphi^{\hloc}_h$ and the exact half-step single-bond window
flow $\varphi^{W_{\mathrm{win}}}_{h/2}$---generated by $W_{\mathrm{win}}=W(q_3-q_2)$ in local
window coordinates $(q_1,\dots,q_4,p_1,\dots,p_4)\in\R^8$---are defined on compact sets
$\mathcal K\subset\R^{2P}$ and $\mathcal K'\subset\R^8$, respectively, and satisfy
\[
 \sup_{z\in\mathcal K}\|\Phil(z)-\varphi^{\hloc}_h(z)\|_2\le\varepsilon_\Phi,\qquad
 \sup_{w\in\mathcal K'}\|\Sint_{\mathrm{win}}(w)-\varphi^{W_{\mathrm{win}}}_{h/2}(w)\|_2\le\varepsilon_S.
\]
Assume further that $\Phil$ and $\Sint_{\mathrm{win}}$ are globally Lipschitz with respect to the
Euclidean norm with constants $\Lambda_\Phi$ and $\Lambda_S$, and set
$\Lambda'_S=\max(1,\Lambda_S)$.

\begin{theorem}[Propagation of local approximation errors]\label{thm:T2}
Let weight B be used with $P\ge4$ and $N=KP$ ($K\in\Z_{\ge1}$), and write
$\phi_1=\varphi^{H_1}_h$ and $\phi_2=\varphi^{H_2}_{h/2}$. Suppose the local approximation and
global Lipschitz conditions above hold, the interface-window states of $x$ and of
$\phi_1(\phi_2(x))$ lie in $\mathcal K'$, and the patch states of $\phi_2(x)$ lie in
$\mathcal K$. Then
\begin{equation}\label{eq:T2_prop}
 \|\widehat\Psi_h(x)-\Psih(x)\|_N\le\eta,\qquad
 \eta=\frac{(1+\Lambda'_S\Lambda_\Phi)\,\varepsilon_S+\Lambda'_S\,\varepsilon_\Phi}{\sqrt P}.
\end{equation}
If these three state-containment conditions hold with $x$ replaced by $\Psih^k(x)$ for every
$0\le k<n$, then
\[
 \|\widehat\Psi_h^n(x)-\Psih^n(x)\|_N\le\eta\sum_{j=0}^{n-1}\Lambda^j,\qquad
 \Lambda=(\Lambda'_S)^2\Lambda_\Phi.
\]
\end{theorem}
\begin{proof}
Insert $\Sint^\otimes(\Phil^\otimes(\phi_2(x)))$ and
$\Sint^\otimes(\phi_1(\phi_2(x)))$ between $\widehat\Psi_h(x)$ and $\Psih(x)$,
giving three differences for the first interface, patch, and second interface approximations. Since $K$ disjoint block differences
each bounded by $\varepsilon$ in $\|\cdot\|_2$ have global Euclidean norm at most
$\sqrt K\,\varepsilon$, and since $\Phil^\otimes$ and $\Sint^\otimes$ are globally
$\Lambda_\Phi$- and $\Lambda'_S$-Lipschitz in $\|\cdot\|_2$, the three stage replacements have
global Euclidean norms bounded by $\Lambda'_S\Lambda_\Phi\sqrt K\,\varepsilon_S$,
$\Lambda'_S\sqrt K\,\varepsilon_\Phi$, and $\sqrt K\,\varepsilon_S$. Summing these bounds and
dividing by $\sqrt N$, using $\sqrt{K/N}=P^{-1/2}$, gives~\eqref{eq:T2_prop}. Because
$\widehat\Psi_h$ is globally $\Lambda$-Lipschitz in $\|\cdot\|_2$ (and hence in $\|\cdot\|_N$),
telescoping $\widehat\Psi_h^n(x)-\Psih^n(x)$ over the $n$ steps yields the multi-step bound.
\end{proof}

Combining Theorem~\ref{thm:T2} with the weight-B estimate~\eqref{eq:T1-B} under their joint
hypotheses gives the one-step total error bound
\begin{equation}\label{eq:T2}
 \|\widehat\Psi_h(x)-\varphi^H_h(x)\|_N\le\eta+C\,h^3P^{-1/2}.
\end{equation}
If the three local state-containment conditions in Theorem~\ref{thm:T2} hold at every
split state $\Psih^k(x)$, $0\le k<n$, and the flow-containment
conditions stated before~\eqref{eq:T1_global} also hold, then
\[
 \|\widehat\Psi_h^n(x)-\varphi^H_{nh}(x)\|_N
 \le\eta\sum_{j=0}^{n-1}\Lambda^j+C\,T\,e^{LT}h^2P^{-1/2},\qquad nh\le T.
\]

For fixed patch width $P$, local approximation errors, and Lipschitz constants, increasing the
number of patches $K$ introduces no additional $N$-dependent factor into these bounds. The factor
$P^{-1/2}$ in~\eqref{eq:T2_prop} reflects per-site normalisation: because $\varepsilon_\Phi$
measures Euclidean error across all $2P$ variables of a patch, this factor alone does not imply
higher accuracy at larger $P$. Finally, these bounds are conditioned on the local errors
$\varepsilon_\Phi$ and $\varepsilon_S$; a small composite error achieved during global trajectory
training does not by itself identify or bound the individual component errors relative to the
exact subflows.

\paragraph{Several substeps per observation interval.}
For a one-dimensional separable chain with weight B, let $N=KP$, $P\ge4$, and
$\tau=h/k$, where $k\ge1$ is an integer. Write $\widehat\Psi_{h,k}=(\widehat\Psi_\tau)^k$
for the composition of $k$ identical learned substeps. In Theorem~\ref{thm:T2},
take the local errors on the corresponding compact sets relative to the exact
patch flow over $\tau$ and the exact interface flow over $\tau/2$. Denote the
resulting constants by $\eta_\tau$ and $\Lambda_\tau$. Suppose that the local
approximation and Lipschitz hypotheses hold and that the three local state
conditions hold at $\Psi_\tau^j(x)$ for $0\le j<kn$. Applying
Theorem~\ref{thm:T2} over $kn$ substeps gives
\[
 \|\widehat\Psi_{h,k}^{\,n}(x)-\Psi_\tau^{kn}(x)\|_N
 \le \eta_\tau\sum_{j=0}^{kn-1}\Lambda_\tau^j.
\]
Under the additional hypotheses of the weight-B splitting estimate,
including the flow-containment conditions preceding~\eqref{eq:T1_global}
at step size $0<\tau\le h_0$, we obtain, for $nh\le T$,
\[
 \|\widehat\Psi_{h,k}^{\,n}(x)-\varphi^H_{nh}(x)\|_N
 \le \eta_\tau\sum_{j=0}^{kn-1}\Lambda_\tau^j
       + C T e^{LT}\frac{h^2}{k^2\sqrt P}.
\]
At fixed $h$, the bound on the splitting error decreases as $k^{-2}$.
The first term includes all errors in approximating the two local flows,
including those due to their internal discretisation. Both the local errors
and the amplification factors can vary with $k$.

\section{Local symplectic networks and trajectory training}\label{sec:learned}

We train shared local maps from global trajectories. For weight B we use
H{\'e}non networks on patches and either gradient shears or H{\'e}non networks
at interfaces. For one-dimensional lattices we also study how the weights
A, B and C affect a structured composition of site and bond shears.

\subsection{H{\'e}non parametrisation}\label{sec:param}
Consider local canonical variables $(q,p)\in\R^{2d_{\rm loc}}$, with $d_{\rm loc}=P$ for a one-dimensional patch
and $d_{\rm loc}=P^2$ for a two-dimensional patch. For interface maps, the corresponding
values are $4$ and $4P$, respectively (Section~\ref{sec:what}). Following Burby, Tang, and
Maulik~\cite{burby2021fast}, a scalar function $V:\R^{d_{\rm loc}}\to\R$ and a shift $\zeta\in\R^{d_{\rm loc}}$
define the elementary H{\'e}non map
\begin{equation}\label{eq:henon}
 H_{V,\zeta}(q,p)=\bigl(p+\zeta,\;-q+\nabla V(p)\bigr).
\end{equation}
This map composes the canonical rotation $(q,p)\mapsto(p,-q)$, a gradient shear, and a
translation. Four compositions of the same map form a H{\'e}non layer
$\mathcal H_{V,\zeta}=H_{V,\zeta}^{\,4}$, which equals the identity when $V\equiv0$, for any
$\zeta$. The patch network stacks independently parameterised layers,
\[
 \Phil_\theta=\mathcal H_{V_4,\zeta_4}\circ\cdots\circ\mathcal H_{V_1,\zeta_1}.
\]
We use four layers for the patch map and two layers when a H{\'e}non interface map is required.

The scalar functions in the H{\'e}non layers and the interface shear potentials use
two-hidden-layer networks
\[
 V(y)=c^\top\sigma\!\left(W_2\sigma(W_1y+b_1)+b_2\right).
\]
The gradient $\nabla V$ is evaluated by an explicit matrix expression obtained from the chain
rule. Setting every output weight vector $c$ to zero initialises the H{\'e}non layers and
potential shears to the identity.

For $C^2$ scalar functions, the gradient shears and their compositions are classical $C^1$
symplectic maps. We use ELU with $\alpha=1$, whose first derivative is bounded and globally
Lipschitz. For finite weights in the displayed network, $\nabla V$ is therefore globally
Lipschitz. The resulting shears and their inverses are Lipschitz, and their Jacobians satisfy
the symplectic condition almost everywhere. Finite products and compositions of these
bi-Lipschitz maps retain these properties. Symplecticity of the ELU-based models below is
understood in this almost-everywhere sense.

We also use two controls with the same patch layout and parameter sharing. The Separable
control replaces the patch network by four layers of gradient shears, each updating
\[
 p\leftarrow p-\tfrac12\nabla V_\ell(q),\qquad
 q\leftarrow q+\nabla T_\ell(p),\qquad
 p\leftarrow p-\tfrac12\nabla V_\ell(q),
\]
where $T_\ell,V_\ell$ are independent scalar networks of the same form as above; its interface
remains a potential shear. The MLP control replaces the patch map by a residual
perceptron $\Phil_\theta(x)=x+f_\theta(x)$ and replaces the interface potential gradient by a
general vector network.

\subsection{Structured symplectic parametrisation}\label{sec:structured}
For one-dimensional chains we also exploit the decomposition into site and
nearest-neighbour terms. Feng and Wang~\cite{feng1998variations} studied Hamiltonians for which an
explicit Euler step gives the exact flow. Compositions of symplectic shears
also underlie SympNets~\cite{jin2020sympnets}. We use the ridge Hamiltonian
flow of Tapley~\cite[Section~3.1, eq.~(13)]{tapley2024symplectic}
as a local building block. We share its parameters across sites and across
bonds of the same type and apply the spatial weights of Section~\ref{sec:abc}
to the respective generators.

Consider the Hamiltonian $G(z)=F(v^\top z)$, with $f=F'$ and
canonical matrix $J$. Since $v^\top Jv=0$, the projection $v^\top z$ is
constant along the flow. The exact time-$t$ map and its inverse are therefore
\[
  \mathcal R_t(z)=z+tJv f(v^\top z),\qquad
  \mathcal R_t^{-1}=\mathcal R_{-t}.
\]
For $z_i=(q_i,p_i)^\top$, take $v_\ell=(\cos\beta_\ell,\sin\beta_\ell)^\top$.
A site shear adds $tJv_\ell f_\ell(v_\ell^\top z_i)$ to $z_i$. For a bond
$(i,i+1)$ the Hamiltonian depends on $v_\ell^\top(z_{i+1}-z_i)$, giving
\[
  (z_i,z_{i+1})\longmapsto(z_i-g_{i,\ell},z_{i+1}+g_{i,\ell}),\qquad
  g_{i,\ell}=tJv_\ell f_\ell\bigl(v_\ell^\top(z_{i+1}-z_i)\bigr).
\]
Here $J$ acts on a single canonical pair. Each bond shear preserves the
projections at both endpoints. All bonds with the same direction can thus be
updated simultaneously by adding their contributions at each site.

We use four site directions and two bond directions, with separate parameters
for each direction. The scalar functions are
\[
 f_\ell(u)=\sum_{m=1}^5 c_{\ell m}
       \bigl[\alpha_\ell\tanh(u/\alpha_\ell)\bigr]^m,\qquad \alpha_\ell>0.
\]
The five coefficients, angle and scale for each direction give 42 parameters
shared across the lattice and across substeps. Each $f_\ell$ is smooth with
bounded derivative, so these shears are everywhere symplectic and globally
bi-Lipschitz for fixed finite parameters.

\subsection{Assembly of patch and interface maps}\label{sec:what}
\paragraph{H{\'e}non networks and controls.}
For a one-dimensional separable chain, let $N=KP$ and $P\ge4$. The learned step is
\begin{equation}\label{eq:learned}
 \widehat\Psi_h
 =\Sint_\vartheta\circ\Bigl(\bigotimes_{j=0}^{K-1}\Phil_\theta\Bigr)\circ\Sint_\vartheta,
 \qquad
 \Phil_\theta:\R^{2P}\to\R^{2P}.
\end{equation}
Around each cut bond $(jP-1,jP)$, the interface map uses the ordered window
$(jP-2,jP-1,jP,jP+1)$, with indices taken modulo $N$. The exact bond potential depends
only on the two central sites. Including one neighbour on either side allows the learned
potential to depend on the surrounding state while keeping the windows disjoint for
$P\ge4$. The interface update is
\[
 \Sint_\vartheta(q,p)
 =\Bigl(q,\;p-\tfrac12\nabla_q\sum_{j=0}^{K-1}
 V_\vartheta(q_{jP-2},q_{jP-1},q_{jP},q_{jP+1})\Bigr).
\]
The same scalar network $V_\vartheta:\R^4\to\R$ is used at every interface and in both outer
stages. Each window gradient is embedded into the corresponding global coordinates. The step
factor $h$ is absorbed into $V_\vartheta$, so the summed window potential represents
$hV_{\rm int}$ in the abstract interface shear. For the MLP control, the interface
instead adds $\tfrac12 g_\vartheta(q_{{\rm win},j})$ to each window's momenta, where
$g_\vartheta:\R^4\to\R^4$ is not constrained to be a gradient field.

On a two-dimensional $n\times n$ periodic lattice, take $P\ge4$ with $P\mid n$ and use
$K=(n/P)^2$ patches. The shared patch map acts on $\R^{2P^2}$. Each vertical patch boundary
uses a $4\times P$ window containing two columns on either side across the $P$ rows of a
patch. For separable systems, a scalar network $V_\vartheta:\R^{4P}\to\R$ reads the window
coordinates. When the dynamics are invariant under exchanging the coordinate axes, horizontal
interfaces reuse this network on the transposed grid with the same local ordering. Each
interface stage applies the gradient shear of the summed vertical and horizontal window
potentials.

When the total interface Hamiltonian $H_2$ depends on momenta, its flow is generally not a
pure momentum shear. We then use shared two-layer H{\'e}non interface networks. In one
dimension, each network acts on the $\R^8$ canonical state of a four-site window, with all
coordinates followed by all momenta in the listed site order. In two dimensions, it acts on
the $\R^{8P}$ state of each $4\times P$ window. Windows within one direction are disjoint;
the directional updates are composed in a fixed order,
\[
 \Sint_\vartheta=\Sint_{\rm horiz}\circ\Sint_{\rm vert}.
\]
For axis-exchange-symmetric systems, the horizontal update again uses the shared network on
the transposed grid. The complete step calls this interface map before and after the patch
update. Its factors have the symplectic regularity described above, including when windows
from different directions overlap. Second-order accuracy of the learned directional composition
is not assumed.

\paragraph{Weighted site and bond shears.}
Let $U_{\ell,\boldsymbol a}(t)$ and $B_{\ell,\boldsymbol b}(t)$ denote the site
and bond shears of Section~\ref{sec:structured}, with $t$ replaced by $ta_i$
at site $i$ and by $tb_i$ on bond $(i,i+1)$. We number the site and bond
directions separately. For maps $D_1,\ldots,D_m$, write
\[
 \mathcal P(D_1,\ldots,D_m)
 =D_1\circ\cdots\circ D_{m-1}\circ D_m\circ D_{m-1}\circ\cdots\circ D_1.
\]
With the weights suppressed on the right, set
\begin{align*}
 U_{\boldsymbol a}(t)&=\mathcal P(U_1(t/2),U_2(t/2),U_3(t/2),U_4(t)),\\
 B_{\boldsymbol b}(t)&=\mathcal P(B_1(t/2),B_2(t)),\\
 M_{\boldsymbol a,\boldsymbol b}(t)&=B_{\boldsymbol b}(t/2)\circ U_{\boldsymbol a}(t)
                  \circ B_{\boldsymbol b}(t/2)\qquad(\boldsymbol a\ne\boldsymbol0).
\end{align*}
For a bond-only stage we use $M_{\boldsymbol0,\boldsymbol b}(t)=B_{\boldsymbol b}(t)$.
Writing $\overline{\boldsymbol a}=\boldsymbol1-\boldsymbol a$ and likewise for
$\boldsymbol b$, the learned step is
\[
 \widehat\Psi_{h,k}=
 \left[M_{\overline{\boldsymbol a},\overline{\boldsymbol b}}(1/(2k))
 \circ M_{\boldsymbol a,\boldsymbol b}(1/k)
 \circ M_{\overline{\boldsymbol a},\overline{\boldsymbol b}}(1/(2k))\right]^k.
\]
The coefficients absorb $h$, so the arguments denote fractions of the observation
interval. With $P=8$, weight A uses two patch families shifted by four sites.
The outer stages for B act only on cut bonds, whereas those for C use the
complementary tent weights on the bonds. For B the two-site map extends to the
four-site window of Theorem~\ref{thm:T2} by leaving the two outer sites unchanged.
Application of the theorem still requires the local approximation and state
conditions at each substep.

\begin{remark}[Commuting bond shears]
For weights B and C, suppose that all elementary bond Hamiltonians commute
pairwise under the Poisson bracket, including those for different directions.
This holds, for example, for collinear bond directions. Then
$B_{\boldsymbol1-\boldsymbol b}(t)\circ B_{\boldsymbol b}(t)=B_{\boldsymbol1}(t)$.
Combining the adjacent bond stages on either side of the site update gives
the unpartitioned composition
$B_{\boldsymbol1}(1/(2k))\circ U_{\boldsymbol1}(1/k)\circ B_{\boldsymbol1}(1/(2k))$
at each substep for the same parameters. This identity concerns the internal
shear composition. The learned directions are free to vary, and the identity
need not hold for general patch flows.
\end{remark}

With fixed patch width, network dimensions and substep count, the parameter count is independent of the
number of sites. Batched evaluation of the patches and interface windows requires $O(N)$
operations per step, with $N=n^2$ in two dimensions.

\subsection{Trajectory training and size transfer}\label{sec:training}
Given $M$ trajectories $\{x_j^{(m)}\}_{j=0}^{n_{\rm step}}$, each with $n_{\rm step}$ time steps
of size $h$ on a fixed lattice of $N$ sites ($N=n^2$ in two dimensions), training uses only the global states, without local
Hamiltonian, potential, or subflow labels.

\paragraph{H{\'e}non networks and controls.}
Define the mean-squared per-site increment
\[
 s^2=\frac1{Mn_{\rm step}}\sum_{m=1}^{M}\sum_{j=0}^{n_{\rm step}-1}
 \|x_{j+1}^{(m)}-x_j^{(m)}\|_N^2,
\]
and assume $s^2>0$. For an integer rollout length $1\le R\le n_{\rm step}$, the loss is
\[
 \mathcal L_R=\frac1{s^2R}\sum_{r=1}^{R}\mathbb E_{m,j}
 \bigl\|\widehat\Psi_h^{\,r}(x_j^{(m)})-x_{j+r}^{(m)}\bigr\|_N^2,
\]
where trajectory indices and starting points are sampled uniformly with $0\le j\le n_{\rm step}-R$.
Predictions are generated recursively without replacing intermediate predictions by reference
states.

Both stages of training jointly optimise $(\theta,\vartheta)$ using Adam with exponential
learning-rate decay and gradient clipping. The first stage uses $R=1$. In the second stage,
$R$ increases in integer steps from $2$ to $8$ over the first half of the iterations and
remains at $8$ thereafter; the training trajectories contain at least eight steps. The local
symplectic models start from the identity. The MLP control uses the same
initialisation by zeroing the final layers of both its patch residual and interface networks.

\paragraph{Structured maps.}
For a fixed sample $\mathcal D_R$ of trajectory and starting-index pairs, we minimise
\[
 \mathcal J_R(\theta)=\frac{1}{R|\mathcal D_R|}
 \sum_{(m,j)\in\mathcal D_R}\sum_{r=1}^R
 \frac{\|\widehat\Psi_{h,k}^{\,r}(x_j^{(m)})-x_{j+r}^{(m)}\|_N^2}{r^2}.
\]
We stack the prediction errors at each offset $r$ divided by
$r\sqrt{NR|\mathcal D_R|}$ into a vector $e$, so that
$\|e\|_2^2=\mathcal J_R$. With $D$ the Jacobian of $e$ with respect to
the parameters, a damped Gauss--Newton step solves
\[
 (D^\top D+\lambda I)\delta\theta=-D^\top e.
\]
We accept a step if it decreases the loss and divide $\lambda$ by four.
Otherwise we retain the parameters and multiply $\lambda$ by ten.
We restrict $\lambda$ to $[10^{-14},1]$ and initialise it to $10^{-7}$
in the first stage and $10^{-8}$ at the start of each subsequent stage. We use double
precision and forward differences with increment $10^{-6}$.

For each system and training data set, the initial fit uses cubic shears
on sites and alternating sets of disjoint bonds for 30 iterations.
We initialise the cubic model with zero coefficients, site angles
$(0,\pi/2,\pi/4,-\pi/4)$ and bond angles $(0,\pi/2)$. This initial fit
uses four substeps for all subsequent choices of $k$. Starting
from this fit, we train each weighted composition for 16 iterations with
$\alpha_\ell=4$, initialising the fourth- and fifth-degree coefficients at zero.
Both stages use the same 256 one-step pairs. The final stage uses 64 windows
of length $R=4$ and 10 iterations. We optimise the coefficients, angles and
scales jointly, with
$\alpha_\ell=4\exp(\min\{3,\max\{-2,\xi_\ell\}\})$
and initial $\xi_\ell=0$. The number $R$ counts observation intervals, each
of which contains $k$ substeps.

After training, the parameters, patch width, substep count and time step remain fixed. Deployment at a new
compatible size changes only the number of patches and interface windows: $P\mid N$ in one
dimension and $P\mid n$ in two dimensions. This transfer enlarges the periodic domain at fixed
lattice spacing and local interaction law.


\section{Numerical experiments}\label{sec:experiments}
We first examine the splitting with accurately computed subflows and then
compare the learned maps on separable and non-separable lattices. We finally
study how the spatial weights affect accuracy under a fixed time budget.

\subsection{Experimental setup}\label{sec:setup}\label{sec:eval}
We use the periodic chains~\eqref{eq:H} with $r=q_{i+1}-q_i$ and potentials
\[
\begin{array}{lll}
\mathrm{FPUT} & U(q)=0 & W(r)=r^2/2+0.25r^3/3+0.1r^4/4,\\
\mathrm{Toda} & U(q)=0 & W(r)=e^r-r-1,\\
\mathrm{KG} & U(q)=\omega^2 q^2/2+\gamma q^4/4 & W(r)=\kappa r^2/2.
\end{array}
\]
Unless specified otherwise, $\omega=\kappa=1$ and $\gamma=0.1$.
The two-dimensional FPUT and KG lattices have nearest-neighbour bonds
along both coordinate axes. Section~\ref{sec:dnls} treats DNLS lattices.

We generate the initial coordinates and momenta from independent Gaussian
Fourier coefficients, remove the zero mode and apply the filter
$\exp[-(2\pi\ell|\xi|)^2/2]$, where $\xi$ is frequency in cycles per
lattice spacing and $\ell=2$ by default. After the inverse transform we
normalise each field to unit root-mean-square and multiply both by
$Au$, with $u\sim\mathcal U(0.5,1.5)$ and $A=0.3$ for Toda or $0.5$ otherwise.
We record trajectories on $[0,20]$ at intervals of $h=0.2$. Double-precision
reference solutions use internal steps no larger than $0.005$ with the
fourth-order Yoshida method~\cite{yoshida1990} for separable systems or
Strang splitting of on-site phase rotations and Fourier dispersion for DNLS.

We train on $256$ trajectories at $N=64$ with $P=8$ in one dimension and
$128$ trajectories at $32^2$ with $P=4$ in two dimensions. We then
apply the local models at $1024$ and $128^2$ sites, respectively, keeping
the parameters, patch width, step size and lattice spacing fixed.
H{\'e}non-B and Structured-B denote the two parametrisations of
Section~\ref{sec:learned} with weight B. Structured-B uses $42$ parameters,
$k=4$ substeps and the damped Gauss--Newton iteration of Section~\ref{sec:training}.
We compare with Separable and MLP on the same patch layout, G-SympGNN
(denoted by SympGNN)~\cite{varghese2024sympgnn} and Global H{\'e}non,
which we train separately at each size. H{\'e}non-B and the four baselines
use two stages of $5\times10^4$ Adam updates each, with exponential
learning-rate decay from $10^{-3}$ to $10^{-5}$ per stage.

We report relative state and energy errors
\[
 \err@t=\frac{\|\widehat x(t)-x(t)\|_N}{\|x(t)\|_N},\qquad
 \Delta E@t=\frac{|H(\widehat x(t))-H(x_0)|}{|H(x_0)|}.
\]
A trajectory survives if its energy stays finite and $\Delta E@t<0.1$
at every step through $t=400$. We cap non-finite errors and errors above
$10^3$ at $10^3$. For each training seed we take the median over
$32$ test trajectories in one dimension or $16$ in two dimensions.
In one dimension we use the sixteenth smallest error.
We report the medians of these errors and of the survival fractions over
three training seeds.

\subsection{Splitting accuracy and stability}\label{sec:oracle}
\begin{figure}[t]
\centering
\includegraphics[width=\textwidth]{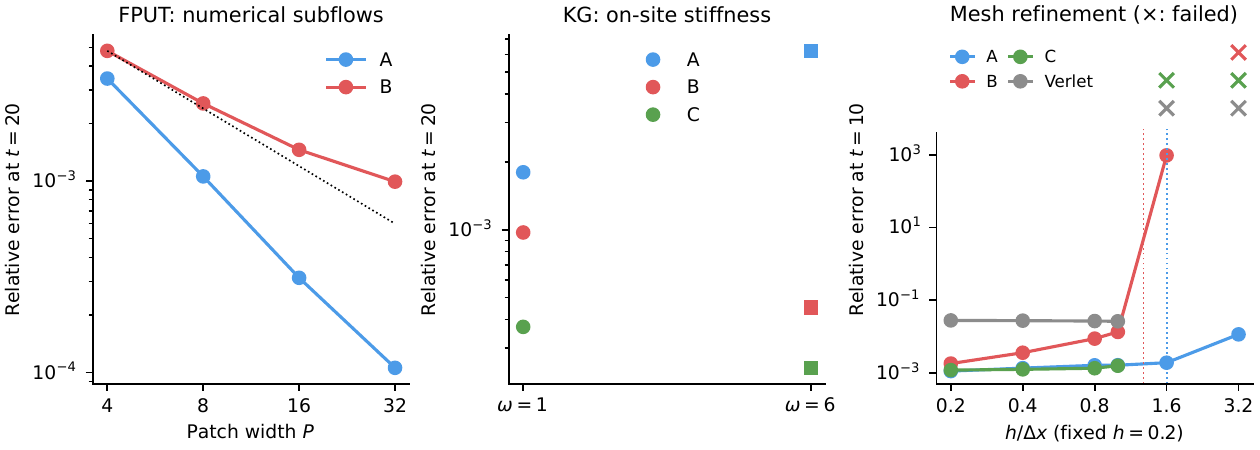}
\caption{Splitting tests with high-accuracy numerical patch subflows, using the
$H_1$-outer Strang ordering and the pooled relative error. Left: error at $t=20$ versus
$P\in\{4,8,16,32\}$ on nonlinear FPUT ($N=256$, $h=0.4$, $16$ trajectories, $\ell=4$);
the dotted guide is proportional to $P^{-1}$.
Centre: error at $t=20$ of weights A, B, and C on nonlinear KG chains with
$(\omega,\gamma,A)=(1,0.1,0.5)$ and $(6,1.0,0.3)$ ($N=256$, $P=8$, $h=0.2$, $16$
trajectories, $\ell=4$). Right: KG mesh refinement (domain length $64$, physical patch width
$P\Delta x=8$, fixed $h=0.2$, $\kappa=\Delta x^{-2}$, $8$ trajectories, physical filter scale
$\ell\Delta x=2$), with St{\"o}rmer--Verlet as a reference, showing the error at $t=10$
against $h/\Delta x$; crosses in separate rows above the curves mark failed runs
(non-finite error or pooled error at least $10^3$), and dotted lines mark the approximate fixed-$P=8$ linear reference thresholds of weights B and A
(B at $1.28$; A at $1.59$, rounded to $1.6$ in the plot).}\label{fig:oracle}
\end{figure}

We compute linear subflows by matrix exponentials and potential shears
exactly. For nonlinear patch flows we use fourth-order Yoshida steps of
at most $0.01$ on fixed lattices and $0.05\Delta x$ under refinement,
halving these steps for the reference solutions. The linear tests use
$H_2$ in the outer stages and Figure~\ref{fig:oracle} uses $H_1$.

For the linear KG chain ($\gamma=0$)
with $N=KP$, let $A_1$ and $A_2$ denote the generators of the two subflows. The
$P$-periodicity of the weights gives the Bloch decomposition
\begin{equation}\label{eq:bloch}
 M_h=e^{hA_2/2}e^{hA_1}e^{hA_2/2}
 \sim\bigoplus_{j=0}^{K-1}M_h(2\pi j/K),\qquad
 \varrho(M_h)=\max_j\varrho\bigl(M_h(2\pi j/K)\bigr),
\end{equation}
in which each block has dimension $2P$ and $\varrho$ denotes the spectral radius.
Scaling $p$ by $1/\sqrt\kappa$ and $t$ by $\sqrt\kappa$ leaves the two
parameters $h\sqrt\kappa$ and $\omega/\sqrt\kappa$. For $\omega=0$,
$\kappa=1$, $P=8$ and $K=2,4,8,16,32$, the spectral radius first exceeds
$1+10^{-6}$ at approximately $1.59$, $1.28$ and $1.10$ for A, B and C,
respectively, compared with $1.00$ for St{\"o}rmer--Verlet. Thus at fixed
$P$ the scans indicate $h\lesssim\Delta x$ when $\kappa=\Delta x^{-2}$.
The neutral centre-of-mass mode can still produce linear drift.

For $\omega=\kappa=1$ and $h=0.02$, we take the median of
$c_3=\|\Psih(x)-\varphi_h^H(x)\|_N/h^3$ over $16$ random states.
At $N=64$, log-log fits over $P=4,8,16,32$ give exponents $-1.56$,
$-0.53$ and $-0.30$ for A, B and C. The exponent for B is close to
$-1/2$ in~\eqref{eq:T1-B}. At $P=8$, the relative spreads
$\max/\min-1$ over the tested sizes from $32$ to $128$ are $4\%$,
$20\%$ and $21\%$, respectively.

The nonlinear FPUT experiment takes $N=256$, $h=0.4$, and $\ell=4$, and uses $16$ trajectories
to compute the pooled relative error
\[
 \left(\frac{\sum_m\|\widehat x^{(m)}(t)-x^{(m)}(t)\|_2^2}{\sum_m\|x^{(m)}(t)\|_2^2}\right)^{1/2}
\]
at $t=20$ (Figure~\ref{fig:oracle}, left). As $P$ increases from $4$ to $32$, the error of A
decreases from $3.4\times10^{-3}$ to $1.1\times10^{-4}$ and that of B from
$4.8\times10^{-3}$ to $1.0\times10^{-3}$, with empirical fits $P^{-1.7}$ and $P^{-0.76}$.

For nonlinear KG at fixed spacing, C gives the smallest error in both
tests in Figure~\ref{fig:oracle}. The error ratios of A to B are $1.8$
and $13.7$ for $\omega=1$ and $6$, respectively.
The mesh-refinement experiment is carried out on a periodic KG domain of length $64$, with
fixed physical patch width $P\Delta x=8$, physical filter scale $\ell\Delta x=2$, and macro
step $h=0.2$ (Figure~\ref{fig:oracle}, right). At the tested points with $h/\Delta x\le1.0$,
the errors of all three weights at $t=10$ are below $1.4\times10^{-2}$. At $h/\Delta x=1.6$,
the error of B reaches $9.7\times10^2$, and the computations with C and St{\"o}rmer--Verlet
fail; at $h/\Delta x=3.2$, B fails as well. The errors of A at these two points are
$1.9\times10^{-3}$ and $1.1\times10^{-2}$. In this experiment $P$ changes with the mesh, and
the linear thresholds obtained at fixed $P=8$ serve only as a reference.

\subsection{Prediction accuracy and transfer across lattice sizes}\label{sec:c4}\label{sec:c2}\label{sec:c2d}\label{sec:cost}
We compare the six models on the same test trajectories at each size
(Table~\ref{tab:main}). All local models are trained at $N=64$.

\begin{table}[t]
\centering\footnotesize
\caption{Prediction on the separable chains. For each chain the columns give
$\err@20$ at $N=64$ and $1024$, followed by $\Delta E=\Delta E@400$ at
$N=1024$. Global H{\'e}non is trained separately at each size. Bold entries mark
column minima. The symbol $\ge10^3$ denotes the error cap.}\label{tab:main}
\setlength{\tabcolsep}{2pt}
\begin{tabular}{@{}l ccc ccc ccc@{}}
\toprule
 & \multicolumn{3}{c}{FPUT} & \multicolumn{3}{c}{Toda} & \multicolumn{3}{c}{KG} \\
\cmidrule(lr){2-4}\cmidrule(lr){5-7}\cmidrule(lr){8-10}
Model & $64$ & $1024$ & $\Delta E$ & $64$ & $1024$ & $\Delta E$ & $64$ & $1024$ & $\Delta E$ \\\midrule
H{\'e}non-B & 3.57e-2 & 3.72e-2 & 1.05e-2 & 3.79e-2 & 2.79e-2 & 1.81e-2 & 1.98e-2 & 1.98e-2 & 0.149 \\
Structured-B & \textbf{4.05e-4} & \textbf{3.43e-4} & \textbf{5.33e-4} & \textbf{5.57e-4} & \textbf{5.02e-4} & 6.10e-3 & \textbf{3.71e-4} & \textbf{5.75e-4} & \textbf{2.84e-6} \\
Separable & 1.88e-2 & 1.90e-2 & 3.20e-3 & 1.64e-2 & 1.27e-2 & 2.27e-3 & 3.02e-2 & 2.83e-2 & 5.41e-3 \\
Global H{\'e}non & 0.121 & 1.09 & $\ge10^3$ & 0.138 & 1.24 & $\ge10^3$ & 9.77e-2 & 220 & $\ge10^3$ \\
SympGNN & 3.21e-3 & 2.19e-3 & 1.29e-3 & 1.83e-3 & 1.67e-3 & \textbf{2.17e-3} & 2.29e-3 & 2.13e-3 & 1.84e-4 \\
MLP & 8.23e-3 & 4.72e-3 & 5.10 & 6.28e-3 & 3.57e-3 & 0.116 & 1.23e-2 & 1.20e-2 & 4.57e-2 \\
\bottomrule
\end{tabular}
\end{table}

Structured-B gives the smallest state error on all three chains at both
sizes. At $t=20$, SympGNN has the smallest state errors among the four
baselines, with errors $3.3$ to $7.9$ times those of Structured-B.
After a sixteen-fold increase in the number of sites, the errors of
Structured-B on FPUT, Toda and KG are $3.43\times10^{-4}$,
$5.02\times10^{-4}$ and $5.75\times10^{-4}$, respectively. At $t=40$,
twice the length of the training window, the corresponding errors are
$1.05\times10^{-3}$, $2.24\times10^{-3}$ and $8.96\times10^{-4}$.
Structured-B again has the smallest errors at both sizes.

\begin{figure}[t]
\centering
\includegraphics[width=.91\textwidth]{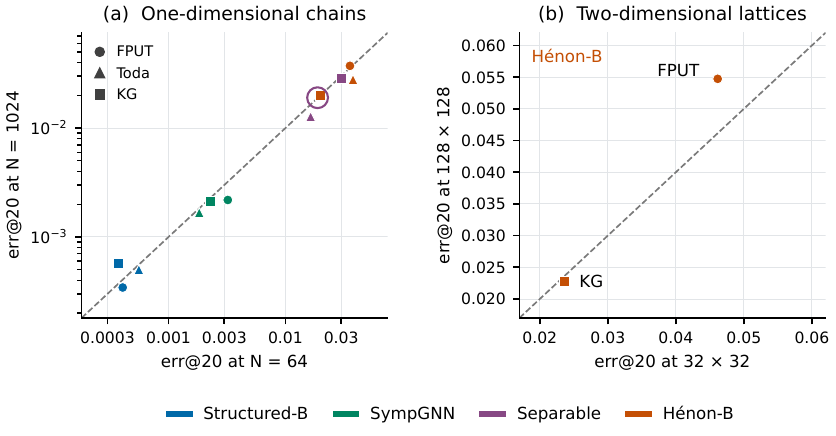}
\caption{State errors at $t=20$ before and after transfer at fixed lattice spacing.
The diagonal marks equal errors. In (a) the open circle for Separable on
FPUT nearly coincides with the square for H{\'e}non-B on KG.}\label{fig:transfer}
\end{figure}

Figure~\ref{fig:transfer} shows that both parametrisations retain comparable
accuracy after transfer.
The two-dimensional experiments use $4\times4$ patches and transfer from $32\times32$ to
$128\times128$, that is, from $2{,}048$ to $32{,}768$ phase-space dimensions. The state error
of H{\'e}non-B changes from $0.024$ to $0.023$ on KG and from $0.046$ to $0.055$ on FPUT. At the target
size, the long-time energy errors are $4.1\times10^{-3}$ and $4.6\times10^{-3}$, and the
survival fraction is $100\%$ in both cases.

\begin{figure}[t]
\centering
\includegraphics[width=\textwidth]{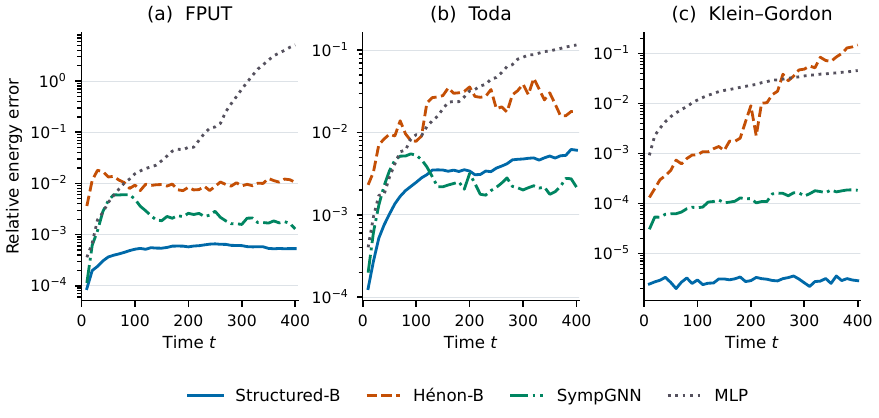}
\caption{Relative energy errors at $N=1024$, sampled every $50$ macro
steps ($h=0.2$). At each time we take the median over all $32$ trajectories
for each seed and then the median over seeds. The vertical scales differ.}\label{fig:energy}
\end{figure}

At $N=1024$ all $32$ test trajectories of Structured-B satisfy the energy
criterion at every step for each chain and each of the three training seeds.
The median survival fractions of Separable and SympGNN are also $100\%$.
Structured-B has the smallest $\Delta E@400$ on FPUT and KG. On Toda,
its more accurate state predictions are accompanied by an energy error of
$6.10\times10^{-3}$, compared with $2.17\times10^{-3}$ for SympGNN and
$2.27\times10^{-3}$ for Separable.
Figure~\ref{fig:energy} shows that the energy error of Structured-B
on KG stays near $10^{-6}$ at the sampled times. On FPUT the median
energy error of MLP exceeds unity at $t=400$.

\subsection{Non-separable DNLS systems}\label{sec:dnls}
Local Hamiltonians with coordinate--momentum coupling are a direct application of the general
H{\'e}non patch map. We consider the periodic DNLS lattice~\cite{kevrekidis2009dnls}
\begin{equation}\label{eq:dnls}
 H(q,p)=\frac12\sum_i\bigl[(q_{i+1}-q_i)^2+(p_{i+1}-p_i)^2\bigr]
 +\frac g4\sum_i\bigl(q_i^2+p_i^2\bigr)^2,\qquad g=1,
\end{equation}
together with its two-dimensional version, in which the bond sum runs over both coordinate
directions.

The on-site quartic term couples $q_i$ and $p_i$, and the inter-patch bonds contain both
coordinate and momentum differences. H{\'e}non-B therefore uses two-layer H{\'e}non interface maps and
keeps the patch assembly used for the separable chains. In one dimension
we also use the structured shears of Section~\ref{sec:structured}.

Theorem~\ref{thm:T1} covers
exact-subflow splitting of~\eqref{eq:dnls} on bounded state sets at sufficiently small steps;
Theorem~\ref{thm:T2} remains restricted to one-dimensional separable chains with weight B as in~\eqref{eq:H}. In two dimensions
under weight B, the cut-bond Laplacians of the two directions have the forms
\[
 L_{\rm cut}\otimes I,\qquad I\otimes L_{\rm cut},
\]
where $L_{\rm cut}$ is the graph Laplacian of the cut bonds in one dimension and
$\otimes$ denotes the Kronecker product.
Thus the corresponding exact interface flows commute. The learned directional maps are instead
composed in the fixed order of Section~\ref{sec:what}.

With $P=8$ and $16$ trajectories, we approximate each patch flow by
$20$ Strang substeps and use reference steps of at most $0.0025$.
Halving $h$ successively from $0.4$ to $0.1$ reduces the median state
error at $t=10$ by a factor of about four each time.

\begin{table}[t]
\centering\small
\caption{DNLS predictions. In one dimension all models tested at a given
size use the same initial states.
We use $P=8$ in one dimension and $P=4$ in two dimensions.
Bold entries mark the smallest errors among the models tested at
each one-dimensional size.}\label{tab:dnls}
\begin{tabular}{@{}llccc@{}}
\toprule
Model & Lattice size & $\err@20$ & $\Delta E@400$ & Survival \\\midrule
Structured-B & $64$ & \textbf{6.29e-3} & \textbf{1.07e-4} & 1.00 \\
H{\'e}non-B & $64$ & 0.241 & 0.183 & 0.38 \\
Global H{\'e}non & $64$ & 0.779 & 0.500 & 0 \\
MLP & $64$ & 1.41 & 0.590 & 0 \\\midrule
Structured-B & $1024$ & \textbf{7.98e-3} & \textbf{1.50e-4} & 1.00 \\
H{\'e}non-B & $1024$ & 0.223 & 0.115 & 0.44 \\
MLP & $1024$ & 1.33 & 1.30 & 0 \\\midrule
H{\'e}non-B        & $32^2$   & 0.115 & 0.26      & 0.25 \\
H{\'e}non-B        & $128^2$  & 0.090 & 0.15      & 0.25 \\
Global H{\'e}non & $32^2$   & 227   & $\ge10^3$ & 0    \\
\bottomrule
\end{tabular}
\end{table}

On the DNLS chain, Structured-B gives the smallest state and energy
errors at both sizes (Table~\ref{tab:dnls}). All $32$ trajectories survive
through $t=400$ for every training seed. At $N=1024$ the median state
error increases from $7.98\times10^{-3}$ at $t=20$ to $1.84\times10^{-2}$
at $t=40$. In two dimensions the state error of H{\'e}non-B changes
from $0.115$ to $0.090$ after transfer, with a survival fraction of
$25\%$ at both sizes.

\subsection{Spatial weights, substeps and computational cost}\label{sec:weights-cost}
We use the structured maps of Section~\ref{sec:structured} on four
one-dimensional systems. Each model has four site directions, two bond
directions and $42$ trainable parameters. For weights A, B and C we take
$P=8$. For comparison, an unpartitioned model applies a bond half-step, a site step and
a bond half-step on the full periodic chain. For each system and each
training data set, we start from the same cubic fit and use the same
training samples for all four models. We train separate models for
$k=1,2,4$ substeps per observation interval $h=0.2$, with a final
prediction horizon of $R=4$ observation intervals.

We use one set of initial states to select $k$ under the time constraint
and an independent set of $32$ test trajectories per size to evaluate
prediction errors. Structured-B with $k=4$ uses the same parameters as in
Tables~\ref{tab:main} and~\ref{tab:dnls}, but the test states here are different.

Both the inner and outer stages of A involve site and bond updates.
For B and C the outer stages involve only bonds. We time one macro step
for a batch of $32$ trajectories at $N=1024$ on an NVIDIA GeForce RTX 4060
Laptop GPU using double precision and CUDA graphs. The implementation
applies the spatial weights to arrays spanning the full chain.
After warm-up we interleave the models in random order and time only
the propagation. Each measurement averages $14$ steps. We report the
median of $15$ measurements, five for each of the three training seeds.

\begin{table}[t]
\centering\small
\caption{Structured maps at $N=1024$. The upper rows give $\err@20$
for $k=4$. The lower rows give test error and time (ms) for the value of
$k$ minimising validation error within $4$~ms per batch and macro step.
Bold entries denote the lowest errors at the precision shown within each group.}
\label{tab:budget}\label{tab:fixed-k}
\begin{tabular}{@{}lccccc@{}}
\toprule
Weight & $k$ & FPUT & Toda & KG & DNLS \\\midrule
\multicolumn{6}{c}{Fixed substep count}\\
A & 4 & \textbf{1.36e-4} & \textbf{1.77e-4} & 6.51e-4 & \textbf{5.69e-3} \\
B & 4 & 3.72e-4 & 5.11e-4 & \textbf{5.18e-4} & 6.14e-3 \\
C & 4 & 3.72e-4 & 5.11e-4 & \textbf{5.18e-4} & 6.05e-3 \\
\midrule
\multicolumn{6}{c}{Time budget of $4$ ms}\\
A & 2 & 4.84e-4 / 3.44 & 6.21e-4 / 3.49 & 8.34e-4 / 3.44 & 7.32e-3 / 3.51 \\
B & 4 & \textbf{3.72e-4} / 3.09 & \textbf{5.11e-4} / 3.15 & \textbf{5.18e-4} / 3.10 & 6.14e-3 / 3.62 \\
C & 4 & \textbf{3.72e-4} / 3.51 & \textbf{5.11e-4} / 3.09 & \textbf{5.18e-4} / 3.44 & \textbf{6.05e-3} / 3.10 \\
\bottomrule
\end{tabular}
\end{table}

At fixed $k=4$, the errors of A on FPUT and Toda are about $37\%$ and
$35\%$ of those of B, respectively. The difference persists at $t=40$,
when A gives errors of $4.43\times10^{-4}$ and $7.63\times10^{-4}$
and B gives $1.24\times10^{-3}$ and $1.93\times10^{-3}$.
On KG both B and C give smaller errors than A. On DNLS the median error of A
is smallest, but the relative spread $\max/\min-1$ over the three weights
is only about $8\%$, much smaller than on FPUT and Toda.

Under the $4$~ms budget A takes two substeps and B and C take four.
On FPUT and Toda this reverses the ordering at fixed $k$, with both
B and C giving smaller errors than A. All configurations selected under
this budget (Table~\ref{tab:budget}) have $100\%$ survival through $t=400$ for each
of the three training seeds.

For the unpartitioned model the same budget selects $k=4$, the largest
count tested. On FPUT, Toda and KG, its errors at $t=20$ are
$3.72\times10^{-4}$, $5.11\times10^{-4}$ and $5.18\times10^{-4}$,
respectively, matching B and C to the precision shown but at lower cost
($2.02$, $2.02$ and $2.01$~ms per batch and macro step). On DNLS,
weight C reduces the error from $6.54\times10^{-3}$ to $6.05\times10^{-3}$
and increases the time from $2.02$ to $3.10$~ms.

The remark in Section~\ref{sec:what} gives a sufficient
condition for equality of the three updates at fixed parameters. To measure
the difference between B and C, we retain the parameters learned with B
and change only the weights to C. On a separate sample at $N=64$ we divide
the norm of the difference between the two updates by the norm of the
state increment for B. With $k=4$, the relative differences range from
$6.1\times10^{-8}$ to $1.2\times10^{-7}$ on the separable chains and are
about $2.2\times10^{-4}$ on DNLS. This test measures agreement over one
macro step and does not establish commutativity of the learned bond flows.
\section{Discussion and conclusion}\label{sec:discussion}\label{sec:conclusion}
We have developed a weighted patch-splitting method for learning symplectic
flow maps on periodic Hamiltonian lattices. Spatial weights divide the
Hamiltonian into decoupled patch Hamiltonians and complementary interactions.
We learn the corresponding local maps from global trajectories using
H{\'e}non networks or structured compositions of site and bond shears.
At fixed patch width, local model size and substep count, the parameter
count is independent of the number of sites $N$ and each step costs $O(N)$.
For general local Hamiltonians, our size-uniform bounds for splitting with
exact subflows quantify how weight differences and their spatial distribution
affect the error. For one-dimensional separable chains with weight B, we
also derive conditional bounds that separate the propagation of local
approximation errors from the splitting error when each observation interval
contains one or more substeps.

At fixed lattice spacing, the learned maps retained comparable finite-time
accuracy when applied without retraining to lattices with sixteen times as
many sites. The H{\'e}non parametrisation allowed us to use the same assembly
for separable and non-separable systems in one and two dimensions, including
DNLS lattices with coordinate--momentum coupling. On the three separable
chains, the structured model with weight B used only $42$ parameters and
achieved median relative state errors below $6\times10^{-4}$ at $t=20$ after
transfer from $64$ to $1024$ sites. It also gave the smallest relative
energy errors at $t=400$ on FPUT and Klein--Gordon in Table~\ref{tab:main}.
On Toda, SympGNN and Separable gave smaller energy errors. On the
one-dimensional DNLS lattice with $1024$ sites, Structured-B attained
a median relative energy error of $1.50\times10^{-4}$ at $t=400$,
with all test trajectories satisfying the energy criterion.
The choice of
weights affects accuracy, stability and computational cost. With four
substeps per macro step, A gave smaller state errors than B and C on FPUT
and Toda. Under the $4$~ms budget per batch and macro step in
Table~\ref{tab:budget}, B and C
could take four substeps compared with two for A and gave smaller errors
on both chains.

A natural next step is to select the spatial weights, patch width and
substep count adaptively, taking account of the splitting error, the local
approximation error and the computational cost. Another question is how to
extend the analysis of local approximation errors to non-separable
interfaces and compositions of overlapping interface maps in two dimensions.
The DNLS results motivate improving the long-time accuracy of H{\'e}non-B
and extending the structured parametrisation to two-dimensional lattices.
\bibliographystyle{siamplain}
\bibliography{references}
\end{document}